\documentclass[11pt]{amsart}
\usepackage[margin=1.1in]{geometry}
\usepackage{amsmath,amssymb,amsthm}
\usepackage[hidelinks]{hyperref}

\newtheorem{theorem}{Theorem}[section]
\newtheorem{proposition}[theorem]{Proposition}
\newtheorem{lemma}[theorem]{Lemma}
\theoremstyle{remark}
\newtheorem{remark}[theorem]{Remark}
\renewcommand{\sec}{\operatorname{sec}}

\title{Persistence of minimal tori near the round product $S^2\times S^2$}

\begin{document}
\author{Dmitri Burago}
\address{Department of Mathematics, The Pennsylvania State University, PA, USA}
\email{dburago@gmail.com}

\author{Hongda Qiu}
\address{School of Mathematics, Georgia Institute of Technology, GA, USA}
\email{hqiu@gatech.edu}

\begin{abstract}
The products of great circles in the unit round $S^2\times S^2$
form a four-dimensional family of totally geodesic tori. Each has
Morse index two and nullity eight. We compute the reduced area to
fourth order in the four null directions transverse to the family.
The resulting quartic has an isolated critical point of local
gradient degree one. Since the parameter space of product tori has
Euler characteristic one, a degree argument gives a nearby minimal
torus for every sufficiently small $C^{2,\alpha}$ perturbation of the
ambient metric.
\end{abstract}
\maketitle

\section{The product family and its Jacobi fields}

Let $g_0$ be the product of the unit round metrics. For great circles
$\gamma_i$ with unit normals $n_i$, the torus
$T=\gamma_1\times\gamma_2$ is totally geodesic, flat, and of area
$4\pi^2$. Reversing a normal leaves the corresponding circle unchanged.
The family of tori is therefore parametrized by
\[
 \mathcal N=\mathbb{RP}^2\times\mathbb{RP}^2.
\]
We work with unparametrized tori, using normal graphs as local
coordinates.

Arclength coordinates on $T$ are denoted by $s_1,s_2$, each of
period $2\pi$. The normal fields $\nu_1=(n_1,0)$ and $\nu_2=(0,n_2)$
are parallel. Write a normal field as $u\nu_1+w\nu_2$.

\begin{proposition}\label{prop:jacobi}
The second-variation operator, with $-\Delta$ nonnegative, is
\[
 L(u,w)=(-\Delta u-u,-\Delta w-w).
\]
It has index two and nullity eight. Four null directions are tangent
to $\mathcal N$. The $L^2$-orthogonal complement to these four
directions in the kernel consists of the pairs
\begin{equation}\label{eq:modes}
 u=a_1\cos s_2+a_2\sin s_2,\qquad
 w=b_1\cos s_1+b_2\sin s_1,\qquad a,b\in\mathbb R^2.
\end{equation}
\end{proposition}

\begin{proof}
The second fundamental form vanishes. The normal second variation
formula \cite[\S3]{Simons} gives curvature terms $u^2$ and $w^2$ in the two normal directions,
respectively. Thus the quadratic form is the integral of
$|\nabla u|^2+|\nabla w|^2-u^2-w^2$. The eigenvalues on each component
are $m^2+n^2-1$. The two constant fields give the negative eigenspace.
In each component the four first Fourier modes give the kernel.

Tilting $\gamma_1$ changes $u$ by a first Fourier mode in $s_1$.
Tilting $\gamma_2$ changes $w$ by a first Fourier mode in $s_2$.
The other modes are exactly \eqref{eq:modes}.
\end{proof}

Denote the rank-four bundle of fields \eqref{eq:modes} over
$\mathcal N$ by $E$. The two norms $|a|$ and $|b|$ are well defined
under changes of the arclength origins, orientations and normal
signs.

\section{The reduced area}

For a fixed $T$, let $p_i(s_i)$ be its two great circles.
A normal graph has components
\[
 X_1=\cos u\,p_1+\sin u\,n_1,\qquad
 X_2=\cos w\,p_2+\sin w\,n_2.
\]
Solve the area equation in the $L^2$-orthogonal complement of the
full eight-dimensional Jacobi kernel. The implicit function theorem
applies there because $L$ is invertible on that complement, including
on its two negative eigendirections. This gives an area function
$f_0$ on a neighbourhood of the zero section of $E$.

\begin{proposition}\label{prop:quartic}
In the fibre coordinates \eqref{eq:modes}, the reduced area satisfies
\begin{equation}\label{eq:quartic}
 f_0(T,a,b)=4\pi^2+P(a,b)+O(|(a,b)|^6),\qquad
 P(a,b)=-\frac{\pi^2}{4}
   \bigl(|a|^4+|b|^4-4|a|^2|b|^2\bigr).
\end{equation}
The vertical derivative of the error is $O(|(a,b)|^5)$, uniformly
over $\mathcal N$.
\end{proposition}

\begin{proof}
Simultaneous reflection across the two great circles sends a normal
field to its negative and preserves the area. Thus all odd Taylor
terms of the graph area at zero vanish. On a kernel field $\xi$,
the first variation is $O(|\xi|^3)$, so the complementary solution
$\psi(\xi)$ is $O(|\xi|^3)$ by invertibility on the complement.
The area change from substituting $\xi+\psi(\xi)$ is
$O(|\xi|^3\|\psi(\xi)\|+\|\psi(\xi)\|^2)=O(|\xi|^6)$.
Consequently the quartic can be computed on the uncorrected graph
\eqref{eq:modes}. Smoothness and Taylor's theorem also give the
corresponding order-five estimate for the vertical derivative.

On this graph $u=u(s_2)$ and $w=w(s_1)$. The induced metric is diagonal,
with entries $\cos^2u+(w')^2$ and $\cos^2w+(u')^2$. Put
\[
 A=-u^2+(w')^2,\qquad B=-w^2+(u')^2.
\]
The quartic part of the area density is
\[
 \frac{u^4+w^4}{6}+\frac{AB}{4}-\frac{A^2+B^2}{8}.
\]
The average of the quadratic part is zero. For a first Fourier mode
with amplitude $r$, the averages of its square, its fourth power,
and the product of its square with the square of its derivative
are $r^2/2$, $3r^4/8$, and $r^4/8$, respectively. Products involving
the two independent circle variables factor under averaging.
The quartic density therefore has mean
\[
 -\frac{|a|^4+|b|^4}{16}+\frac{|a|^2|b|^2}{4}.
\]
Multiplying by $4\pi^2$ gives \eqref{eq:quartic}. Smoothness at the
round metric and compactness of $\mathcal N$ give the uniform
remainder and its vertical derivative estimate.
\end{proof}

\begin{lemma}\label{lem:degree}
The quartic $P$ is harmonic, $\nabla P$ vanishes only at the
origin, and its local degree there is $+1$.
\end{lemma}

\begin{proof}
Write $\alpha=\pi^2/4$. The identities
$\Delta|a|^4=16|a|^2$ and
$\Delta(|a|^2|b|^2)=4(|a|^2+|b|^2)$ give harmonicity. The two
components of the gradient are
\[
 4\alpha a(-|a|^2+2|b|^2),\qquad
 4\alpha b(-|b|^2+2|a|^2).
\]
If both $a$ and $b$ are nonzero at a critical point, then each
squared norm must be twice the other. If one vector vanishes, the
other must also vanish.

For the degree, write $z=(a_1,a_2,b_1,b_2)$ and perturb $P$ by
$\delta\sum_{i=1}^4 d_i z_i^2$, with $0<d_1<d_2$ and
$0<d_3<d_4$. For small $\delta>0$, the gradient homotopy is
nonzero on the boundary of a fixed small ball. At a critical point,
at most one coordinate in each pair can be nonzero. If one
coordinate in each pair were nonzero, then $|a|^2-2|b|^2>0$ and
$|b|^2-2|a|^2>0$, which is impossible.

The origin is now a strict minimum and contributes $+1$. The two
other critical points on axis $i$ satisfy
$z_i^2=\delta d_i/(2\alpha)$. At each, the radial Hessian
eigenvalue is $-4\delta d_i$. The eigenvalue in the other coordinate
$j$ of the same pair is $2\delta(d_j-d_i)$, and those in the
opposite pair are $2\delta(d_k+2d_i)$. Thus the two axes in each
pair contribute opposite signs to the degree, with equal
multiplicities. The total degree is $+1$.
\end{proof}

The quartic takes both signs in every neighbourhood of zero. On
the unit sphere, $P<0$ is given by $|a|^2|b|^2<1/6$ and consists
of two neighbourhoods of circles, each retracting to its core
circle. This describes the saddle geometry at the round metric.

\section{Persistence under perturbations}

\begin{theorem}\label{thm:persist}
Fix $0<\alpha<1$. Every metric sufficiently close to $g_0$ in
$C^{2,\alpha}$ has an embedded minimal torus near $\mathcal N$.
The neighbourhood of $\mathcal N$ may be prescribed in advance
by taking the metric sufficiently close.
\end{theorem}

\begin{proof}
Use local trivializations along $\mathcal N$ given by rotations
of the two spheres. In a fixed trivialization write the graph
section as $v=\xi+\psi$, where $\xi\in E$ and $\psi$ is
$L^2$-orthogonal to the full Jacobi kernel. Use the round
$L^2$ pairing on the reference torus to express the first
variation in graph coordinates as
\[
 D_v\mathcal A(T,g,v)[\zeta]=\langle\mathcal G(T,g,v),\zeta\rangle_{L^2}.
\]
Here $\mathcal A$ is the graph area. The pairing initially comes
from integration by parts for smooth test fields and extends to
$C^1$ graph velocities. In the first-variation equation the
coefficients depend on $g$ and its first derivatives.
For $0<\beta<\alpha$, evaluating these coefficients on a
$C^{2,\beta}$ graph gives a continuously differentiable equation
map to $C^{0,\beta}$ in $(T,g,v)$, with the metric in
$C^{2,\alpha}$. Differentiation uses at most two derivatives of
$g$, and the strict inequality $\beta<\alpha$ gives continuity
of the composition with the second derivatives in the target
H\"older norm. This is the normal-graph formulation of the local
variational setup for varying metrics \cite{White}.

Project $\mathcal G$ onto the $L^2$ complement of the kernel.
At $(g_0,0)$ its derivative in $\psi$ is $L$ on that
complement, an isomorphism from $C^{2,\beta}$ to $C^{0,\beta}$
on the respective complements by the elliptic estimate and
the spectrum in Proposition~\ref{prop:jacobi}. The implicit
function theorem gives $\psi=\psi(T,g,\xi)$.
The projections are intrinsic to the reference tori. The
solutions agree under changes of rotation trivialization by
uniqueness, and compactness of $\mathcal N$ gives a uniform
neighbourhood of the zero section. Set
$f_g(T,\xi)=\mathcal A(T,g,\xi+\psi(T,g,\xi))$.

At the complementary solution $\mathcal G$ belongs to the full
Jacobi kernel. A vertical derivative of $f_g$ pairs it with
the corresponding vector of $E$, since $D_\xi\psi$ lies in
the complement. To treat the remaining kernel directions,
differentiate the graph under a base tilt and subtract its
tangential velocity. Equivalently, express its velocity as a
vertical graph velocity modulo the tangent plane of the graph.
This pointwise projection is well defined by transversality
for small graphs. Its $L^2$ projections onto the four tilting
modes form an invertible matrix for small $(g-g_0,\xi)$,
since they give a basis at the zero graph. This only requires
the first variation on $C^1$ velocities. Thus if $df_g=0$,
the pairings first remove the $E$ component of $\mathcal G$
and then remove the tilting component. The entire first
variation vanishes. The graph is embedded in the chosen
normal tubular neighbourhood. The implicit function theorem
and the area functional also give $C^1$ continuity of $f_g$
as $g$ varies.

Choose a bundle metric and a horizontal splitting of the tangent
bundle of $E$. On a closed disc bundle $D_\rho(E)$ of sufficiently
small fixed radius, the vertical derivative of $f_0$ is nonzero
on the boundary. In fact Lemma~\ref{lem:degree} and homogeneity
give $|\nabla P(\xi)|\geq c|\xi|^3$, and
Proposition~\ref{prop:quartic} gives an error of order five.
The boundary remains free of zeros for nearby metrics and
through the straight-line homotopy from $df_g$ to $df_0$.

Identify the differentials with vector fields using the splitting
and the bundle metric. The vector field of $f_0$ is homotopic,
through fields with no boundary zeros, to the vertical field
$\nabla P$. To see this, first remove its horizontal component,
then interpolate its vertical component to $\nabla P$. The
boundary estimate holds throughout.

To compute the index of the vertical model on $D_\rho(E)$, add
a small horizontal lift of a vector field on $\mathcal N$ with
isolated zeros. The zeros of the resulting field are exactly the
zeros of the base field on the zero section. In a local bundle
chart, the index at each zero is the product of its base index
and the fibre degree $+1$. By the Poincar\'e--Hopf theorem \cite[\S6]{Milnor}, the total
index is
\[
 \chi(\mathcal N)=\chi(\mathbb{RP}^2)^2=1.
\]
This integer index is defined for vector fields also when the
manifold is nonorientable, since changing coordinates changes both
the source and target orientations in the local index. Homotopy
invariance gives the same nonzero index for the vector field of
$f_g$, so $f_g$ has a critical point in the interior.
\end{proof}

\begin{remark}
If $\delta=\|g-g_0\|_{C^{2,\alpha}}$, the same reduction gives a
uniform $O(\delta)$ change in the vertical derivative of the
reduced area on a fixed small disc bundle. Indeed, the
complementary solution varies by $O(\delta)$ by the implicit
function theorem, and the vertical derivative is the $E$
projection of $\mathcal G$ at that solution. At a critical point,
the bound $|\nabla P(\xi)|\geq c|\xi|^3$ therefore gives
$|\xi|=O(\delta^{1/3})$. This is an upper bound for displacement
in the transverse Jacobi modes. The argument supplies no
matching lower bound, count of minimal tori, or Morse index
classification of the perturbed tori.
\end{remark}

\section{The Cheeger test case}

Let $g_t$ be the diagonal Cheeger deformation \cite{Ch,Ziller}.
In the convention of \cite[Proposition~1.1]{Ziller}, its metric
endomorphism is
\[
 C_t=I-tK(I+tK^*K)^{-1}K^*,\qquad
 g_t(X,Y)=g_0(C_tX,Y).
\]
Here $K(v)=(v\times p_1,v\times p_2)$ at $(p_1,p_2)$.
For the original product torus $T_{n_1,n_2}$, let $x,y$ denote
its two unit circle tangents in $\mathbb R^3$, with signs chosen
so that $p_1\times x=n_1$ and $p_2\times y=n_2$.

\begin{proposition}\label{prop:cheeger}
Among the product tori, the $g_t$-area is minimized exactly when
$n_1=\pm n_2$, for $t>0$. These tori are totally geodesic and flat.
If $c=n_1\cdot n_2$, then as $t\to0$,
\[
 \operatorname{Area}_{g_t}(T_{n_1,n_2})
 =\frac{4\pi^2}{\sqrt{1+2t}}
  +\frac{\pi^2}{8}(1-c^2)^2t^4+O(t^5).
\]
\end{proposition}

\begin{proof}
Put $P_0=K^*K=2I-p_1p_1^{\mathsf T}-p_2p_2^{\mathsf T}$ and
$N=(n_1,n_2)$. The determinant of the metric restricted to the
torus is
\[
 \det\!\bigl(I_2-tN^{\mathsf T}(I+tP_0)^{-1}N\bigr)
 =\frac{\det(I+t(P_0-NN^{\mathsf T}))}{\det(I+tP_0)}.
\]
Since $P_0-NN^{\mathsf T}=xx^{\mathsf T}+yy^{\mathsf T}$, the
area density is
\[
 \frac{1}{\sqrt{1+2t}}
 \sqrt{\frac{1-\kappa(x\cdot y)^2}
             {1-\kappa(p_1\cdot p_2)^2}},
 \qquad \kappa=\frac{t^2}{(1+t)^2}.
\]
Shifting both arclength variables by $\pi/2$ interchanges the
numerator and denominator inside the square root. The mean of
a positive number and its reciprocal is at least one. Equality
requires $(x\cdot y)^2=(p_1\cdot p_2)^2$ everywhere on the torus.
For distinct great circles this fails at a common point of the
circles, where $(p_1\cdot p_2)^2=1$ and $(x\cdot y)^2=c^2<1$.

For the expansion with distinct circles, choose the same starting
point at one of their intersections. With these arclength origins the
difference and sum of $x\cdot y$ and $p_1\cdot p_2$ are
$(c-1)\cos(s_1+s_2)$ and $(1+c)\cos(s_1-s_2)$, respectively.
Hence the mean of
$\bigl((x\cdot y)^2-(p_1\cdot p_2)^2\bigr)^2$
is $(1-c^2)^2/4$. Averaging the square root with its reciprocal
gives a correction of $\kappa^2/8$ times this mean, up to
$O(\kappa^3)$. This yields the stated coefficient of $t^4$.

When the circles agree, reverse the orientation of one if necessary
so that their normals equal the same vector $n$. Then $P_0n=2n$,
and the induced metric in arclength coordinates has the constant
matrix
\[
 I_2-\frac{t}{1+2t}
 \begin{pmatrix}1&1\\1&1\end{pmatrix}.
\]
It follows that the torus is flat and its area is exactly
$4\pi^2/\sqrt{1+2t}$. Simultaneous reflection across the equatorial
plane is an isometry of $g_t$. It preserves the Cheeger construction
because it normalizes the diagonal rotation action and preserves the
inner product on its Lie algebra. The torus is its fixed set and hence
is totally geodesic. The same tori occur in the Cheeger background
of \cite[proof of Proposition~5.1]{BH}.
\end{proof}

\section{Relation to positive curvature}

For a basis $X,Y$ of a tangent two-plane $\sigma$, use the
curvature-tensor convention in which
\[
 \sec_g(\sigma)=
 \frac{R_g(X,Y,X,Y)}
 {g(X,X)g(Y,Y)-g(X,Y)^2}.
\]
The denominator is the squared $g$-area of the spanning
parallelogram. Thus the numerator itself equals sectional curvature
in a $g$-orthonormal basis. In Cheeger deformation calculations one
may use the basis $C_t^{-1}X,C_t^{-1}Y$ of a moving plane
\cite[\S1]{Ziller}. Its squared $g_t$-area is the denominator needed
to obtain sectional curvature of that moving plane. If $X,Y$ are
coordinate tangent vectors on a surface and $G$ is their metric
matrix, the integrand $\sec_g(\sigma)\,dA$ is
$R_g(X,Y,X,Y)(\det G)^{-1/2}$ times coordinate area.

For any minimal torus $\Sigma$ in a Riemannian four-manifold,
the Gauss equation and Gauss--Bonnet give
\[
 K_\Sigma=\sec(T\Sigma)-\tfrac12|\mathrm{II}|^2,\qquad
 \int_\Sigma\sec(T\Sigma)\,dA
 =\tfrac12\int_\Sigma|\mathrm{II}|^2\,dA.
\]
Thus a minimal torus in a positively curved metric must have
nonzero second fundamental form. The persistence theorem by
itself is compatible with positive curvature. An obstruction
would require another argument, for example an upper bound of
zero on the tangent-plane curvature integral of some persisting
torus. The theorem concerns metrics sufficiently close to the
round product. The Cheeger calculation describes a separate family
and supplies no assertion about how far the persistence
neighbourhood extends.

\end{document}